\documentclass[10pt,reqno]{amsart}
\IfFileExists{lmodern.sty}{%
  \usepackage[T1]{fontenc}%
  \usepackage{lmodern}%
}{}
\usepackage{amssymb}
\usepackage[hidelinks]{hyperref}
\hypersetup{pdftitle={Extremal metrics for coarsenings with countably many exceptional points},
            pdfsubject={General topology and metric geometry},pdfdisplaydoctitle=true}
\numberwithin{equation}{section}
\newtheorem{theorem}{Theorem}[section]
\newtheorem{proposition}[theorem]{Proposition}
\newtheorem{lemma}[theorem]{Lemma}
\newtheorem{corollary}[theorem]{Corollary}
\theoremstyle{definition}
\newtheorem{example}[theorem]{Example}
\newcommand{\N}{\mathbb N}
\newcommand{\R}{\mathbb R}
\newcommand{\Lf}{\mathcal L_F^m(\tau)}
\newcommand{\Df}{\mathcal D_F^m(\tau)}
\newcommand{\G}[2]{G_{#1}(#2)}
\newcommand{\norm}[1]{\lVert#1\rVert}
\newcommand{\cl}[2]{\overline{#1}^{\,#2}}
\newcommand{\rest}[2]{#1|_{#2}}
\DeclareMathOperator{\dist}{dist}
\DeclareMathOperator{\Bor}{Bor}
\title[Extremal metrics for countable exceptional sets]
      {Extremal metrics for coarsenings with countably many exceptional points}

\author{Ahmad ja'afari kalvan$^{*}$}
\address{Department of Mathematics, Tarbiat Modares University, 14115-134, Tehran, Iran}
\email{ahmad.jaafari@modares.ac.ir}
\thanks{$^{*}$Corresponding author}

\author{Ehsan Shahoseini$^{1}$}
\address{School of Mathematics, Institute for Research in Fundamental Sciences (IPM), P.O. Box: 19395-5746, Tehran, Iran}
\email{shahoseini@ipm.ir}
\thanks{$^{1}$ The second author's research was supported by a grant from IPM.}

\date{}


\begin{document}
\begin{abstract}
Given a metric space and prescribed upper bounds on distances from countably
many centers to specified points, we determine when a metric dominated by the
original metric realizes the bounds and keeps the centers closed and discrete.
We prove a reduction theorem that computes the greatest admissible pseudometric
from a weighted graph on the centers and access functions from the ambient
space. The exact separation obstruction is injectivity of the induced map from
the zero-height set into the completion of the center graph. This exposes a
genuinely countable phenomenon: every finite subsystem may be realizable while
the full system collapses. The extremal metric agrees locally with the original
metric at every point of positive height. When the original metric is complete,
the completion of the center graph identifies every missing limit. Every
countable metric of diameter at most one can occur on the centers, even when the original space is
complete and discrete and the bounds in each row form a prescribed null
sequence. For a prescribed coarser topology, we characterize exact local metric
preservation by conditions on its neighborhood bases and determine when
continuous gauges specify a metrizable topology with closed discrete centers.
At the topological level, for a countably infinite exceptional set, a strict
metrizable coarsening preserving the topology on its complement exists
exactly when the original space is noncompact. If the exceptional set is
initially closed and discrete and is required to remain so, the exact
condition is noncompactness of the closure of its complement.
\end{abstract}
\maketitle

\section{Introduction}\label{sec:intro}

Suppose two sequences in a metric space are to acquire two different limits.
If their tails contain pairs at arbitrarily small distances, a metric
dominated by the original one that makes both sequences converge must give
them the same limit. With countably many proposed limits, a chain through
other centers can force the same identification even when every finite
subsystem has a complete metric realization. Our object is to decide which
distance prescriptions preserve the underlying set, which preserve its local
geometry, and which introduce new points in the metric completion.

Write \(\tau=\tau_d\) for the topology of a metric \(d\) on \(X\), let
\(F=\{a_i:i\in I\}\) consist of distinct points, and put \(Y=X\setminus F\).
Our main case is \(I=\N=\{1,2,\ldots\}\). The metric constructions in
Sections~\ref{sec:network} and~\ref{sec:fixed} allow any nonempty index set.
By a coarsening we mean a topology contained in \(\tau\); it is
\emph{strict} if the inclusion is proper. Consider
\begin{equation}\label{eq:family}
 \Lf=\{\sigma\subseteq\tau:\ \sigma\text{ is metrizable and }\
                                  \rest{\sigma}{Y}=\rest{\tau}{Y}\}.
\end{equation}
When \(F\) is \(\tau\)-closed and discrete, let \(\Df\) consist of the
members of \(\Lf\) in which \(F\) is still closed and discrete. We write
\(q\le d\) for pointwise domination on \(X\times X\). Agreement of
\(q\) and \(d\) near a point means equality on \(U\times U\) for a
neighborhood \(U\) open in both topologies.

Compactness gives an immediate obstruction to strict coarsening. If
\((X,\tau)\) is compact and \(\sigma\subseteq\tau\) is Hausdorff, the
identity map from \((X,\tau)\) onto \((X,\sigma)\) is a continuous
bijection from a compact space to a Hausdorff space, hence a homeomorphism.
Thus \(\sigma=\tau\), and the existence of a strict member of \(\Lf\)
requires \((X,\tau)\) to be noncompact.

For countably infinite \(F\), Theorem~\ref{th:compactness} gives the
exact topological thresholds:
\[
 \Lf\ne\{\tau\}
 \quad\Longleftrightarrow\quad (X,\tau)\text{ is noncompact}.
\]
If, in addition, \(F\) is \(\tau\)-closed and discrete, then
\[
 \Df\ne\{\tau\}
 \quad\Longleftrightarrow\quad \cl{Y}{\tau}\text{ is noncompact}.
\]
The closure here is taken inside \(X\) in the original topology \(\tau\).
In the second setting, \(X\) is already noncompact because it contains
the infinite closed discrete subset \(F\); noncompactness of
\(\cl{Y}{\tau}\) is the additional condition for a strict member of \(\Df\).

These criteria concern the existence of strict coarser topologies.
Realizing prescribed distance bounds by a metric dominated by a fixed
\(d\), or representing a specified coarsening by such a metric, requires
the metric criteria developed below. We retain arbitrary metric spaces
in the general representation and extremal-metric theorems, since those
results remain valid in the compact case as well.

The following finite case states the distance obstruction directly in
terms of the input sequences. For subsets \(A,B\) of \(X\), write
\(\dist_d(A,B)=\inf\{d(u,v):u\in A,\ v\in B\}\), with
\(\inf\varnothing=+\infty\).

\begin{theorem}[Separation of tails]\label{th:finite-tails}
Let \(F=\{a_1,\ldots,a_k\}\), \(1\le k<\infty\). For each \(i\), let
\((x_{i,n})_{n\ge1}\) be an injective sequence in \(Y\) whose range is
closed discrete in \(X\), and let \(\lambda_{i,n}>0\) tend to zero
as \(n\to\infty\). Put \(D_{i,N}=\{x_{i,n}:n\ge N\}\).
A metric \(q\le d\) satisfying \(q(a_i,x_{i,n})\le\lambda_{i,n}\)
for all \(i,n\) exists if and only if
\begin{equation}\label{eq:tails}
    \text{for every }i\ne j\text{ there is }N\text{ with }
                   \dist_d(D_{i,N},D_{j,N})>0 .
\end{equation}
Whenever such a metric exists, there is a pointwise greatest one.
It agrees with \(d\) near every point of \(Y\), induces a strict
member of \(\Lf\), and is complete if \(d\) is complete.
\end{theorem}

The hypotheses of Theorem~\ref{th:finite-tails} already imply that
\(X\), and indeed \(\cl{Y}{\tau}\), is noncompact: each \(D_{i,1}\)
is an infinite subset of \(Y\) that is closed and discrete in \(X\).
No additional noncompactness assumption is therefore needed.

We derived a greatest metric at one center
from Hausdorff's collapse construction
\cite[p.~354]{Hausdorff}, \cite[Proposition~2.3]{One}. Ishiki treats the
associated metric quotient \cite[Propositions~2.6 and~2.9]{Ishiki}.
The finite-center paper asks for simultaneous bounds and a criterion for preserving
a fixed metric locally \cite[Section~8, questions~1 and~2]{Finite}.
Theorem~\ref{th:finite-tails} answers the former for prescribed null
sequences. Corollary~\ref{cor:finite-fixed} answers the latter for every
prescribed member of the finite-center family.

The maximality of a shortest-path pseudometric under edge bounds is
classical. Dovgoshey, Martio, and Vuorinen study the related problem of
extending edge weights \emph{exactly} \cite{DMV}. The chain construction for quotient metrics is also standard \cite[Chapter~I.5]{BH}. Here an original metric
is fixed on all of \(X\), and the added inequalities may shorten distances.
The reduction in Theorem~\ref{th:network} computes all interactions using
only the center graph. It gives a criterion for an unchanged topology
on \(Y\) when centers accumulate and, when \(d\) is complete, a description
of the entire completion defect (Theorem~\ref{th:boundary}).
For closed discrete centers the test
reduces to two lower bounds on the original data
(Corollary~\ref{cor:discrete-data}). Theorem~\ref{th:universal}
realizes arbitrary positive intercenter costs with any prescribed null
sequences of bounds. In particular, countably many individually realizable
constraints can force two specified points to coincide.

There is also a topological problem in which no metric \(d\) is fixed
in advance. Kuba \cite{Kuba} studied weaker Hausdorff topologies on the
line agreeing with the usual topology off the origin. When \(Y\) is dense,
a member of \(\Lf\) is a metrizable extension of \(Y\). In the extension
order of Henriksen, Jano\v{s}, and Woods \cite{HJW}, maps fix \(Y\).
Here each point of \(F\) is specified as well, and \(Y\) may fail to be
dense. The finite gauge criterion in \cite{Finite} asks only for separation
of pairs of centers. Section~\ref{sec:gauges} identifies the collective
condition that replaces it. The distinction between the full family and
its closed-discrete subclass also appears in the existence of greatest
lower bounds and of strict coarsenings.

The finite-point and one-point papers are used here as supporting
material. The new countable-center contributions are the reduction of all
distance interactions to the center graph, the completion description via
the map $\pi$, realization of arbitrary countable center metrics with
prescribed null rows, the local-preservation criterion for countable
families, and the failure phenomena for joins and meets. These results
remain meaningful when every finite subsystem is metrically realizable.

Two levels of generality are intentional. The network theorem and the
fixed-topology criterion allow arbitrary nonempty index sets. The gauge
representation for closed discrete centers also extends to \(\ell^1(I)\).
Countability of the exceptional set enters the universal realization,
the Hilbert-cube representation, and the preservation results of
Section~\ref{sec:preservation}. In the join theorem, countability refers
to the family of topologies being joined. The strictness thresholds in
Theorem~\ref{th:compactness} are stated for countably infinite exceptional
sets.

\section{The greatest admissible pseudometric}\label{sec:network}

For each \(i\in I\) choose a set \(S_i\subseteq X\) containing \(a_i\)
and a function \(w_i:S_i\to[0,\infty)\) with \(w_i(a_i)=0\).
The sets \(S_i\) may overlap. Call a pseudometric \(q\)
\emph{admissible} if \(q\le d\) and \(q(a_i,u)\le w_i(u)\) for
\(u\in S_i\). Define
\begin{equation}\label{eq:access}
\begin{aligned}
 g_i(x)&=\inf_{u\in S_i}\{d(x,u)+w_i(u)\},\\
 H(x)&=\inf_{i\in I}g_i(x).
\end{aligned}
\end{equation}
\begin{equation}\label{eq:bridges}
\begin{aligned}
 b_{ij}&=\inf_{\substack{u\in S_i\\ v\in S_j}}
             \{w_i(u)+d(u,v)+w_j(v)\}\\
        &=\inf_{x\in X}\{g_i(x)+g_j(x)\}.
\end{aligned}
\end{equation}
The second equality follows from the triangle inequality in one direction
and the choice \(x=u\) in the other. These quantities are finite, since
each center belongs to its own \(S_i\). In particular \(b_{ii}=0\).
On \(I\), let \(\Delta_{ij}\) be the infimum of the sums
\(\sum_{\ell=1}^m b_{i_{\ell-1}i_\ell}\) over all finite paths
\(i=i_0,\ldots,i_m=j\), including the empty path if \(i=j\).
This is a pseudometric.

\begin{theorem}[Reduction to the centers]\label{th:network}
The pointwise greatest admissible pseudometric on \(X\) is
\begin{equation}\label{eq:extremal}
 P(x,y)=\min\left\{d(x,y),\
       \inf_{i,j\in I}\bigl(g_i(x)+\Delta_{ij}+g_j(y)\bigr)\right\}.
\end{equation}
It satisfies
\begin{equation}\label{eq:center-distance}
 P(a_i,a_j)=\Delta_{ij},\qquad
 P(a_i,x)=\inf_{j\in I}\bigl(\Delta_{ij}+g_j(x)\bigr),\qquad
 \dist_P(x,F)=H(x).
\end{equation}
If \(H(x)>0\), the ball \(B_d(x,H(x)/2)\) is also the \(P\)-ball of
the same radius about \(x\), and \(P=d\) on its square.
\end{theorem}

\begin{proof}
Adjoin a distinct vertex \(c_i\) to \(X\) for each \(i\). Join every pair
of points of \(X\) by an edge of length \(d(x,y)\), and join \(c_i\) to
each \(u\in S_i\) by an edge of length \(w_i(u)\). In particular \(c_i\)
and \(a_i\) have path distance zero. A path between two points of \(X\)
that visits no added vertex costs at least their \(d\)-distance. For a
path visiting added vertices, decompose at successive visits. From \(x\)
to the first vertex \(c_i\), the infimum with no intervening added vertex
is \(g_i(x)\). For two successive added vertices \(c_i,c_j\) it is
\(b_{ij}\), because any consecutive ordinary edges can be replaced by
one \(d\)-edge. The infimum after the last visit to \(c_j\) is \(g_j(y)\).
Conversely, for any fixed finite list of visited vertices, each of these
finitely many infima can be approximated to arbitrary total error.
Taking the infimum over lists gives \eqref{eq:extremal}. The same
decomposition starting at an added vertex gives the first two equalities
in \eqref{eq:center-distance}. For completeness, if $r,s\in I$, then
$\Delta_{ir}\le g_r(a_i)$ and $\Delta_{sj}\le g_s(a_j)$, since one may
choose $a_i$ and $a_j$ in the definitions of the corresponding bridge
costs. Hence every term
\[
 g_r(a_i)+\Delta_{rs}+g_s(a_j)
 \ge \Delta_{ir}+\Delta_{rs}+\Delta_{sj}
 \ge \Delta_{ij}.
\]
The choice $r=i$, $s=j$ gives equality. The same argument with one
endpoint arbitrary gives
\[
 \inf_{r,s}\bigl(g_r(a_i)+\Delta_{rs}+g_s(x)\bigr)
 =\inf_s\bigl(\Delta_{is}+g_s(x)\bigr).
\]
Taking the infimum over $i$ in the second equality yields the third,
since $\Delta_{ii}=0$.

The path pseudometric on \(X\) is admissible. Any admissible \(q\)
extends to the enlarged vertex set as a pseudometric by identifying
\(c_i\) with \(a_i\). On every edge its value is at most the length,
so the triangle inequality gives \(q\le P\).

Being distance to \(F\), \(H\) is \(1\)-Lipschitz for \(P\) and
therefore also for \(d\). Every term in the infimum of
\eqref{eq:extremal} is at least \(H(y)+H(z)\) for endpoints \(y,z\).
Consequently \(P(x,y)<r\le H(x)\) implies \(d(x,y)<r\), and the
converse follows from \(P\le d\). On the resulting common ball of
radius \(r=H(x)/2\), we have \(H(y),H(z)>r\) and \(d(y,z)<2r\).
The minimum in \eqref{eq:extremal} is thus \(d(y,z)\).
\end{proof}

The graph metric, rather than the individual bridge costs, is the exact
countable obstruction. In particular, positivity of every $b_{ij}$ does
not by itself prevent collapse, because a chain of intermediate centers may
have arbitrarily small total cost. The metric quotient of $(I,\Delta)$ and
its completion record precisely which center limits are identified or added.

For one center \(\Delta=0\) and \eqref{eq:extremal} reduces to the
two-term collapse formula \(\min\{d(x,y),g_1(x)+g_1(y)\}\). For
infinitely many centers, even strictly positive \(b_{ij}\) for every
\(i\ne j\) can give \(\Delta_{ij}=0\) for a fixed pair
(Example~\ref{ex:finite-failure}).

\subsection{What happens at distance zero from the centers}

Put \(Z=\{x:H(x)=0\}\); we call \(Z\) the \emph{zero-height set}. Let
\(M\) be the metric completion of the
metric quotient of \((I,\Delta)\), and write \(\iota(i)\) for the point
of \(M\) represented by \(i\). For \(x\in Z\), choose indices \(i_n\)
with \(g_{i_n}(x)\to0\). The estimate
\(\Delta_{ij}\le b_{ij}\le g_i(x)+g_j(x)\) shows that
\(\iota(i_n)\) is Cauchy and that its limit is independent of the choice.
Denote this limit by \(\pi(x)\). In particular \(\pi(a_i)=\iota(i)\).
This definition involves only the input in \eqref{eq:access}--\eqref{eq:bridges}.
We reserve \(M\) for the completion of the center graph. When the
completion of the whole metric space \((X,P)\) is considered below, it
is denoted by \(\widehat{(X,P)}\).

\begin{theorem}[Separation, the subspace topology, and completion]\label{th:boundary}
The greatest admissible pseudometric \(P\) is a metric if and only if
\(\pi:Z\to M\) is injective. In that case the following hold.
\begin{enumerate}
\item[\textup{(a)}] An admissible metric inducing a member of \(\Lf\)
exists if and only if the following implication holds for each
\(y\in Y\cap Z\), all sequences \(y_n\in Y\), and indices \(i_n\in I\).
\begin{equation}\label{eq:network-trace}
 g_{i_n}(y_n)\to0,\quad \iota(i_n)\to\pi(y)\text{ in }M
                         \quad\Longrightarrow\quad d(y_n,y)\to0 .
\end{equation}
When it holds, \(P\) itself induces a member of \(\Lf\).
\item[\textup{(b)}] If \(d\) is complete, the points added in the
completion of \((X,P)\) are canonically identified, isometrically, with
\(M\setminus\pi(Z)\). In particular \(P\) is complete if and only if
\(\pi(Z)=M\).
\end{enumerate}
\end{theorem}

\begin{proof}
Let \(\overline X\) be the metric quotient of (X,P), and let \(T\) be
its completion. By \eqref{eq:center-distance}, the map sending \(i\) to the
image of \(a_i\) is an isometric embedding of the metric quotient of
\((I,\Delta)\) into \(\overline X\). It therefore extends uniquely to an
isometric embedding \(\Phi:M\to T\), whose image is the closure of the center
images. For \(x\in Z\),
\(P(x,a_{i_n})\le g_{i_n}(x)\to0\), so its image in \(T\) is precisely
\(\Phi(\pi(x))\). Thus \(P(x,y)\) equals the distance in \(M\) of their
images when \(x,y\in Z\). For distinct \(x,y\) with \(H(x)+H(y)>0\),
\eqref{eq:extremal} gives \(P(x,y)\ge\min\{d(x,y),H(x)+H(y)\}>0\).
This proves the assertion about injectivity. If it fails no admissible
metric can exist, by maximality.

Suppose \(P\) is a metric. In the remainder of the proof, identify
\(X\) with its image in the metric completion \(T\), and identify
\(M\) with \(\Phi(M)\). Under this identification, the part of \(X\)
lying in the center completion \(M\) is exactly the image of \(Z\),
namely \(\pi(Z)\). At a point of \(Y\) of positive height the
local equality in Theorem~\ref{th:network} already gives the prescribed
topology. At \(y\in Y\cap Z\), the two hypotheses of
\eqref{eq:network-trace} imply \(P(y_n,y)\to0\) by the triangle inequality
in \(T\). Conversely, if \(P(y_n,y)\to0\), then \(H(y_n)\to0\). Choose
\(i_n\) so that \(g_{i_n}(y_n)<H(y_n)+1/n\). The same triangle inequality
gives \(\iota(i_n)\to\pi(y)\). Condition~\eqref{eq:network-trace} is
therefore equivalent to continuity of the inverse identity on the
subspace \(Y\). Finally, if an admissible \(q\) induces the prescribed
topology there, \(q\le P\le d\) gives the same property for \(P\).
This proves (a).

For (b), let \((x_n)\) be \(P\)-Cauchy. Its heights tend to \(L\ge0\).
If \(L>0\), then eventually \(H(x_n)>L/2\). For large \(n,m\), we
have \(P(x_n,x_m)<L\), so \eqref{eq:extremal} forces
\(d(x_n,x_m)=P(x_n,x_m)\). Completeness of \(d\) supplies a limit in
\(X\), also a \(P\)-limit. If \(L=0\), the above choice of \(i_n\)
makes \(P(x_n,a_{i_n})\to0\), and the limit in \(T\) belongs to \(M\).
Since \(M\) is the closure of the centers, its intersection with
\(X\) is exactly \(\pi(Z)\). This proves the isometric identification.
\end{proof}

If \((X,d)\) is compact and \(P\) is a metric, then \(P\le d\) makes
the identity from \((X,d)\) onto \((X,P)\) continuous, hence a
homeomorphism. Consequently \(\tau_P=\tau\), condition
\eqref{eq:network-trace} is automatic, and \((X,P)\) is compact and
complete. Theorem~\ref{th:boundary}\textup{(b)} then gives \(\pi(Z)=M\).
Equality of the two topologies does not require the numerical distances
of \(P\) and \(d\) to coincide.

\begin{example}\label{ex:trace}
Give the set \(X=[0,1]\) the zero-one metric \(d\), so that the original
space is discrete and noncompact. Enumerate the rationals in \(X\) as
\(F=\{a_i\}\), and take \(S_i=X\), \(w_i(x)=|x-a_i|\).
The formula for \(g_i\) gives \(g_i=w_i\) and hence
\(b_{ij}=\Delta_{ij}=|a_i-a_j|\). All points have height zero,
\(M=[0,1]\) with its ordinary metric, and \(\pi\) is the identity
on underlying sets. Thus \(P(x,y)=|x-y|\) separates all points.
Its topology on the irrational points is Euclidean, while their
original topology is discrete. This gives a failure of
\eqref{eq:network-trace} even with an injective \(\pi\).
\end{example}

\subsection{Closed discrete centers}

Write \(s_i^*=\inf_{j\ne i}b_{ij}\), taking this infimum to be \(+\infty\)
if \(I=\{i\}\). Every center path from \(i\) to a different index has
a first edge leaving \(i\), and the path with one edge is allowed. Hence
\begin{equation}\label{eq:rowgap}
               \inf_{j\ne i}\Delta_{ij}=s_i^* .
\end{equation}

\begin{corollary}[A test on the prescribed data]\label{cor:discrete-data}
There is an admissible metric in which \(F\) is closed and discrete if
and only if
\begin{equation}\label{eq:closed-test}
       H(y)>0\quad(y\in Y),\qquad s_i^*>0\quad(i\in I).
\end{equation}
In that case \(P\) is such a metric, agrees with \(d\) near each point
of \(Y\), and induces a member of \(\Df\). If \(d\) is complete,
\(P\) is complete exactly when \((I,\Delta)\) is complete.
\end{corollary}

\begin{proof}
If \(q\) is an admissible metric as stated, distance from \(y\notin F\)
to the closed set \(F\) in \(q\) is positive and is at most \(H(y)\),
by \(q\le P\). Isolation of \(a_i\) in \(F\) gives
\(0<\dist_q(a_i,F\setminus\{a_i\})\le s_i^*\).
Conversely the two inequalities give \(Z=F\) and, by \eqref{eq:rowgap},
a discrete metric on the centers. Thus \(\pi\) is injective and \(F\)
is closed in \(P\) by \eqref{eq:center-distance}. It is also closed
discrete in \(d\), since \(P\le d\). Apply the local assertion of
Theorem~\ref{th:network} and part (b) of Theorem~\ref{th:boundary}.
\end{proof}

When \(I\) is infinite, the conditions of
Corollary~\ref{cor:discrete-data} already force \((X,d)\) to be
noncompact, since they make \(F\) closed and discrete in \(d\).
For finite \(I\), the criterion also applies to compact input spaces.

\begin{proof}[Proof of Theorem~\ref{th:finite-tails}]
Take \(S_i=\{a_i\}\cup D_{i,1}\) with costs \(0,\lambda_{i,n}\).
For \(x\ne a_i\), \(g_i(x)>0\). Otherwise there would be sites with
cost tending to zero and \(d\)-limit \(x\). Besides the center, such a
sequence must have a subsequence of distinct sites of \(D_{i,1}\),
contrary to closed discreteness. Finiteness now gives \(H>0\) on \(Y\).

For \(i\ne j\), the equality \(b_{ij}=0\) means there are sites from the
two rows with both costs and the distance between them tending to zero.
Neither center can occur infinitely often in such a choice. The opposite
row is closed and omits that center, and the centers themselves are
distinct. Thus both indices tend to infinity. Conversely, if
\(\dist_d(D_{i,N},D_{j,N})=0\) for every \(N\), choose a pair from the
\(N\)-th tails at distance \(<1/N\). Both costs tend to zero, giving
\(b_{ij}=0\). By finiteness, \eqref{eq:tails} is exactly positivity of
all the row infima. If a pair fails, \(P(a_i,a_j)=0\) and no admissible
metric exists. Otherwise Corollary~\ref{cor:discrete-data} applies, and
the finite metric space of centers is complete. For every \(i\),
\(x_{i,n}\to a_i\) in \(P\), whereas the original closed discrete row has
no limit in \(X\). This proves strictness.
\end{proof}

\section{Realizing prescribed distances on the centers}\label{sec:realize}

The graph in Theorem~\ref{th:network} can have arbitrary positive edge
weights up to a change of scale. This remains true when every center
must receive a specified sequence with prescribed rates of convergence.

\begin{theorem}[Realization with prescribed null sequences]\label{th:universal}
Let \(I=\N\). Let \(t_{ij}=t_{ji}\in(0,1]\) for \(i\ne j\), and put
\(t_{ii}=0\). For each \(i\) fix positive numbers \(\lambda_{i,n}\to0\).
There exist a countable complete metric space \((X,d)\) with the discrete
topology, distinct centers \(a_i\), and pairwise disjoint rows
\(D_i=\{x_{i,n}:n\ge1\}\subseteq X\setminus F\) such that the bounds
\(q(a_i,x_{i,n})\le\lambda_{i,n}\) give
\begin{equation}\label{eq:realized}
           b_{ij}=t_{ij}\quad(i,j\in I),\qquad
           H(x)>0\quad(x\in X\setminus F).
\end{equation}
In particular, if \(t\) is a metric, the extremal metric \(P\) restricts
to \(t\) on the closed subspace \(F\) and induces the discrete topology
on \(X\setminus F\). Its completion adds precisely the points of the
completion of \((I,t)\) outside \(I\).
\end{theorem}

\begin{proof}
Take distinct symbols \(a_i,x_{i,n}\) for all the indicated indices.
For each fixed \(i\), enumerate \(j\ne i\) and choose distinct
integers \(n(i,j)\) recursively so that
\(\lambda_{i,n(i,j)}<t_{ij}/4\). At each step arbitrarily late indices
are available. For \(i<j\), make the two sites
\(x_{i,n(i,j)}\) and \(x_{j,n(j,i)}\) a two-point block of diameter
\[
       t_{ij}-\lambda_{i,n(i,j)}-\lambda_{j,n(j,i)} .
\]
It lies in \((t_{ij}/2,1]\). Use singleton blocks for all other sites
and for all centers, and set the distance between distinct blocks equal
to one. This defines a metric \(d\le1\). A Cauchy sequence eventually
lies in one finite block, so \(d\) is complete. Every point is isolated.

Use \(S_i=D_i\cup\{a_i\}\) and the stipulated costs. For a fixed
\(i\ne j\), the designated pair gives the value \(t_{ij}\) in
\eqref{eq:bridges}. All other pairs between the two rows, including
their centers, use an edge between blocks and have cost at least one.
Hence \(b_{ij}=t_{ij}\). For a site \(x\), access \eqref{eq:access}
through another block costs at least one. Within its own finite block
all sites have strictly positive prescribed costs. This gives \(H(x)>0\).
If \(t\) satisfies the metric axioms then its path metric is \(t\).
Only the centers have height zero, so Theorems~\ref{th:network}
and~\ref{th:boundary} give the remaining assertions.
\end{proof}

The input space in Theorem~\ref{th:universal} is noncompact, since it
is infinite and discrete. Whenever its extremal pseudometric \(P\) is a
metric, the induced coarsening is strict: each row converges to its center
in \(P\), whereas it does not converge in the original discrete topology.

\begin{example}[Finite solvability and collapse of a fixed pair]\label{ex:finite-failure}
In Theorem~\ref{th:universal} take \(t_{1n}=t_{2n}=2^{-n}\) for
\(n\ge3\) and all other off-diagonal weights equal to one. In particular
\(b_{12}=1\). Retain the constraints from any finite nonempty set of
rows \(J\). Their mutual \(b_{ij}\) are unchanged, the finite graph has
a positive minimum edge weight when \(|J|>1\), and its only zero-height
points are its active centers. Indeed inactive centers are at distance
one from all active sites. Corollary~\ref{cor:discrete-data} supplies a
complete metric for this subsystem with exact local agreement off its
active centers. With all rows present, the center-distance formula and the path-metric
inequalities give
\[
 P(a_1,a_2)\le \Delta_{1n}+\Delta_{n2}
       \le b_{1n}+b_{n2}=2^{1-n}\qquad(n\ge3).
\]
Thus no metric dominated by \(d\) satisfies all of the bounds. The
obstruction can occur with every \(D_i\) closed discrete and with the
same choice \(\lambda_{i,n}=2^{-n}\) in every row.
\end{example}

\begin{corollary}\label{cor:remainder}
Let \(C\) be an infinite separable complete metric space of diameter at
most one, and \(A\subseteq C\) a countably infinite dense subset.
There is a complete discrete input as in Theorem~\ref{th:universal}
such that \((F,P)\) is isometric to \(A\) and
\(\widehat{(X,P)}\setminus X\) is isometric to \(C\setminus A\).
\end{corollary}
\begin{proof}
Enumerate \(A\), use its metric for \(t\), and identify its completion
with \(C\).
\end{proof}

The target completion \(C\) in Corollary~\ref{cor:remainder} may be
compact, even though the original space \(X\) is noncompact.
For \(A=\{2^{-i}:i\in\N\}\) and \(C=A\cup\{0\}\), the centers remain
closed discrete in \(X\) but the extremal metric has one missing limit.
Taking \(C=[0,1]\) and \(A=C\cap\mathbb Q\) produces a countable
space whose extremal metric has uncountably many missing limits.
Thus even a discrete complete original metric and disjoint closed
discrete rows place no countable bound on the size of the remainder.

\begin{example}[Simultaneous convergence on the real line]\label{ex:line}
Use the ordinary distance on \(\R\), put \(a_i=-i\), and prescribe
\[
 x_{i,n}=2^{i-1}(2n-1),\qquad \lambda_{i,n}=2^{-n}
        \qquad(i,n\ge1).
\]
The rows partition the positive integers. Sites belonging to different
centers, including the negative centers themselves, are at least one
unit apart. Hence \(b_{ij}\ge1\) for \(i\ne j\), and the center metric
is uniformly discrete and complete. At a noninteger \(x\), \(H(x)\) is
at least its ordinary distance to \(\mathbb Z\). A positive integer
belongs to just one row, has positive cost there, and is at least one
unit from every other site. At zero all sites are at distance at least
one. Corollary~\ref{cor:discrete-data} gives a complete extremal metric
on \(\R\). Each row converges to its designated negative integer.
Every other point has a common open interval on which all Euclidean
distances are retained.
\end{example}

\section{Preserving a prescribed metric locally}\label{sec:fixed}

The distance bounds in Section~\ref{sec:network} were part of the input.
Now fix a topology \(\sigma\in\Df\) and a compatible metric \(d\) of
the finer topology \(\tau\). We ask whether \(\sigma\) itself admits a
compatible metric \(q\le d\) that agrees locally with \(d\) off \(F\).
All the conditions below use only \(d\) and \(\sigma\)-neighborhoods.

Put \(e_n=2^{-n}\) and \(B_d(U,r)=\{x:\dist_d(x,U)<r\}\).
For each \(i\), choose a decreasing \(\sigma\)-open neighborhood base
\((U_{i,n})_{n\in\N}\) at \(a_i\), and put \(V_{i,n}=B_d(U_{i,n},e_n)\).
Consider these three requirements on the choice of bases.
\begin{enumerate}
\item[\textup{(1)}] For each \(i\) and each \(\sigma\)-neighborhood \(W\)
of \(a_i\), some \(V_{i,n}\) lies in \(W\).
\item[\textup{(2)}] For every \(y\in Y\) there is an \(n\) with
\(y\notin\bigcup_{i\in I}V_{i,n}\).
\item[\textup{(3)}] For every \(i\) there is an \(n\) with
\(V_{i,n}\cap\bigcup_{j\ne i}V_{j,n}=\varnothing\).
\end{enumerate}

\begin{theorem}[A criterion for a fixed topology]\label{th:fixed}
Let \(F\) be closed discrete in \((X,\tau)\) and let \(\sigma\in\Df\).
The following statements are equivalent.
\begin{enumerate}
\item[\textup{(i)}] Some compatible metric \(q\) of \(\sigma\) satisfies
\(q\le d\).
\item[\textup{(ii)}] Such a metric can be chosen equal to \(d\) on a
common neighborhood of each point of \(Y\).
\item[\textup{(iii)}] Bases as above can be chosen to satisfy
\textup{(1)}--\textup{(3)}.
\end{enumerate}
For any choice in \textup{(iii)}, the metric in \textup{(ii)} may be
taken to be the greatest pseudometric below \(d\) satisfying
\(P(a_i,u)\le e_n\) for all \(u\in U_{i,n}\) and all \(i,n\).
\end{theorem}

\begin{proof}
Assume (i). Take \(U_{i,n}=B_q(a_i,e_n)\). If \(x\in V_{i,n}\), choose
\(u\in U_{i,n}\) with \(d(x,u)<e_n\). Since \(q\le d\),

\[
 q(a_i,x)\le q(a_i,u)+q(u,x)\le q(a_i,u)+d(u,x)<2e_n.
\]

Thus \(V_{i,n}\subseteq B_q(a_i,2e_n)\), which proves (1). For (2) use
\(\dist_q(y,F)>0\). For (3) use \(4e_n<\dist_q(a_i,F\setminus\{a_i\})\).
Both inequalities are available because \(F\) is closed discrete in
\(\sigma\).

Assume (iii). Impose all the bounds in the last assertion. In the
notation of Section~\ref{sec:network}, take
\(S_i=\bigcup_n U_{i,n}\) and \(w_i(u)=\inf\{e_n:u\in U_{i,n}\}\).
In particular \(w_i(a_i)=0\). The corresponding function in
\eqref{eq:access} is
\[
    g_i(x)=\inf_{m\ge1}\{e_m+\dist_d(x,U_{i,m})\}.
\]
The nested bases give
\begin{equation}\label{eq:base-sandwich}
       U_{i,n+1}\subseteq\{g_i<e_n\}\subseteq V_{i,n}.
\end{equation}
Indeed \(g_i(x)<e_n\) requires some \(m>n\) with
\(\dist_d(x,U_{i,m})<e_n\). By (2), \(H(y)>0\) for \(y\in Y\).
For fixed \(i\), choose \(n\) as in (3). No point has both
\(g_i<e_n\) and \(g_j<e_n\) for any \(j\ne i\), giving \(b_{ij}\ge e_n\)
by \eqref{eq:bridges}. Thus \eqref{eq:closed-test} holds, and \(P\)
is a metric agreeing locally with \(d\) off \(F\).

For \(0<r<s_i^*\), formula~\eqref{eq:center-distance} and
\eqref{eq:rowgap} give \(B_P(a_i,r)=\{g_i<r\}\). These balls are
cofinal with the prescribed neighborhood base at \(a_i\), by (1) and
\eqref{eq:base-sandwich}. At points of \(Y\), the two ambient
topologies \(\sigma,\tau\) agree, since \(Y\) is open in both and
their subspace topologies agree. Hence \(\tau_P=\sigma\), proving (ii)
and the maximality assertion. Clearly (ii) implies (i).
\end{proof}

\begin{proposition}\label{prop:all-fixed}
Let \(F\) be arbitrary and suppose a compatible metric \(q\le d\) already
exists for \(\sigma\in\Lf\). Write \(K=\cl{F}{\sigma}\). There is a
compatible metric \(P\le d\) for \(\sigma\) satisfying
\[
                   P(z,x)=q(z,x)\qquad(z\in K,\ x\in X).
\]
This metric agrees with \(d\) near every point outside \(K\).
It is greatest among pseudometrics below \(d\) satisfying the bounds
\(P(a_i,x)\le q(a_i,x)\) for all \(i,x\).
\end{proposition}
\begin{proof}
Use \(S_i=X\) and \(w_i(x)=q(a_i,x)\). Then \(g_i=w_i\) because
\(q\le d\), and \(H(x)=\dist_q(x,F)\). Maximality gives \(q\le P\)
and the constraints give equality of all distances from a center.
For \(z\in K\), choose centers tending to \(z\) in \(q\). From
\eqref{eq:extremal}, \(P(z,x)\le g_i(z)+g_i(x)=q(z,a_i)+q(a_i,x)\)
for each \(i\). Taking the limit gives \(P(z,x)=q(z,x)\), so \(q\)
and \(P\) have the same neighborhood filters on \(K\). Off \(K\),
\(X\setminus K\) is a common open set in \(\sigma\) and \(\tau\)
contained in \(Y\). Their ambient topologies agree there and
Theorem~\ref{th:network} gives the asserted local equality with \(d\).
Consequently, on the closed part \(K\) the \(P\)- and \(q\)-neighborhood
filters agree, while on \(X\setminus K\) the \(P\)- and \(d\)-topologies
agree locally and \(\sigma\) and \(\tau\) have the same subspace
topology. Hence \(\tau_P=\sigma\).
\end{proof}

\begin{corollary}[Finite exceptional sets]\label{cor:finite-fixed}
Suppose \(F\) is finite and nonempty and \(\sigma\in\Lf\). There is a
compatible metric \(q\le d\) for \(\sigma\) agreeing with \(d\) near
each point of \(Y\) if and only if for every \(a\in F\) and every
\(\sigma\)-neighborhood \(W\) of \(a\) there is a \(\sigma\)-neighborhood
\(U\) of \(a\) such that
\begin{equation}\label{eq:buffer}
                     \dist_d(U,X\setminus W)>0 .
\end{equation}
\end{corollary}

\begin{proof}
Necessity follows by taking a \(q\)-ball of radius \(r\) about \(a\)
inside a \(q\)-ball of radius \(2r\) contained in \(W\).
Conversely take any decreasing \(\sigma\)-open neighborhood bases.
Under \eqref{eq:buffer}, condition (1) follows by taking \(U_{i,n}\)
inside \(U\) and \(e_n\) smaller than the displayed distance. For a
fixed \(y\notin F\), use (1) at each center with the neighborhood
\(X\setminus\{y\}\). Finiteness supplies one \(n\) working for all of
them, since the \(V_{i,n}\) decrease. Finally choose pairwise disjoint
\(\sigma\)-neighborhoods of the finitely many centers and apply (1)
to all of them at one common index. This gives (3).
Theorem~\ref{th:fixed} applies.
\end{proof}

\begin{example}\label{ex:fixed-fail}
In the real line with Euclidean distance take
\[
 X=\{0\}\cup\{u_n,v_n:n\ge1\},\qquad
 u_n=n,\qquad v_n=n+1/(n+1).
\]
The original subspace is closed and discrete, and \(d\) is complete.
Let \(F=\{0\}\). Give \(X\) the topological sum of the convergent
sequence \(u_n\to0\) (with its limit) and the isolated points \(v_n\).
This is a member of \(\Lf\). Its open set \(W=\{0\}\cup\{u_n:n\ge1\}\)
contains the center, but every neighborhood \(U\) of zero contains
a tail of the \(u_n\), so \(\dist_d(U,X\setminus W)=0\).
A metric \(q\le d\) making \(u_n\to0\) must also make \(v_n\to0\),
because \(q(u_n,v_n)\le 1/(n+1)\). Thus domination by a prescribed
metric imposes a genuine condition even for one center.
\end{example}

\section{Prescribing neighborhoods by gauges}\label{sec:gauges}

From now on \(F=\{a_i:i\in\N\}\) is countably infinite and \(d\)
may be any compatible metric of \(\tau\). The finite criterion of
\cite[Proposition~2.5 and Corollary~3.5]{Finite} uses pairwise disjoint
sublevels. With infinitely many centers, the ambient topology at points
of \(Y\) also requires attention.

\begin{example}\label{ex:ambient}
Take \(X=\{0\}\cup\{1/n:n\in\N\}\) with its Euclidean topology \(\sigma\),
and let \(F=\{1/(2n):n\in\N\}\). Give \(X\) the topology \(\tau\) of the
topological sum of \(Y\), with its Euclidean subspace topology, and \(F\),
with the discrete topology. The coarser space \((X,\sigma)\) is compact,
while \((X,\tau)\) is noncompact because \(F\) is an infinite closed
discrete subspace. We have \(\sigma\in\Lf\), and every point of
\(F\) is isolated in both spaces. Nevertheless \(a_n=1/(2n)\) converges
to \(0\) in \(\sigma\), whereas \(Y\) is a \(\tau\)-open neighborhood
of \(0\) disjoint from the sequence. Thus the neighborhood filters at
all the centers and the subspace topology on \(Y\) do not determine
the coarsening.
\end{example}

A \emph{gauge at \(a_i\)} is a \(\tau\)-continuous map
\(s_i:X\to[0,1]\) with \(s_i^{-1}(0)=\{a_i\}\). For a system
\(s=(s_i)_{i\in\N}\) write
\[
  \G{i}{t}=\{x\in X:s_i(x)<t\}\qquad (t>0).
\]
Following the finite construction, define \(\nu_s\) on \(X\) by
\begin{equation}\label{eq:raw}
 U\in\nu_s\quad\Longleftrightarrow\quad
 U\in\tau\ \text{ and, for each } a_i\in U,\ 
             \G{i}{t}\subseteq U\ \text{for some }t>0 .
\end{equation}
This gives a topology contained in \(\tau\). The condition passes to
unions, and the smaller of two admissible levels works for an intersection.
When \(F\) is \(\tau\)-closed, every \(\tau\)-open subset of \(Y\) is
\(\nu_s\)-open. In particular \(Y\) is then open in \(\nu_s\), so no
choice of gauges in \eqref{eq:raw} produces the topology \(\sigma\) of
Example~\ref{ex:ambient}. Also, \eqref{eq:raw} requires a sublevel
\emph{inside} each open neighborhood of \(a_i\). A sublevel need not
itself be a neighborhood.

For \(i\ne j\) set
\begin{equation}\label{eq:pairwise}
 c_{ij}(s)=\inf_{x\in X}\max\{s_i(x),s_j(x)\}.
\end{equation}
Positivity of \(c_{ij}(s)\) is equivalent to the existence of disjoint
sublevels at \(a_i\) and \(a_j\). It is necessary for Hausdorffness of
\(\nu_s\), since disjoint open neighborhoods contain such sublevels.
The next two examples give separate failures of sufficiency.

\begin{example}[Pairwise separation and inseparable centers]\label{ex:inseparable}
Give \(X=\{p,b\}\cup\{p_n:n\in\N\}\cup\{x_{n,m}:n,m\in\N\}\) the
discrete topology and let \(F=\{p,b\}\cup\{p_n:n\in\N\}\). All the named
points are distinct. Index the gauges by their centers. Give each gauge
value zero at its center and value one elsewhere, with the exceptions
\[
 s_p(p_n)=\frac1{n+1},\qquad
 s_b(x_{n,m})=\frac1{n+1},\qquad
 s_{p_n}(x_{n,m})=\frac1{m+1}.
\]
The pairwise constants for \((p,b)\) and for \((p_i,p_j)\), \(i\ne j\),
are one. Those for \((p,p_n)\) and \((b,p_n)\) are \(1/(n+1)\).
Every \(\nu_s\)-open neighborhood of \(p\) contains all sufficiently
late \(p_n\), and consequently a tail of each corresponding row
\((x_{n,m})_{m\ge1}\). Every open neighborhood of \(b\) contains
\emph{all} entries of all sufficiently late rows. Thus \(p\) and \(b\)
have no disjoint open neighborhoods. For \(0<t\le 1\), the set
\(\{s_p<t\}\) contains no row entries and hence contains no open
neighborhood of \(p\).
\end{example}

The finite proof uses \(\min_{j\ne i}c_{ij}(s)>0\) at each fixed \(i\)
\cite[Lemma~3.3]{Finite}. In Example~\ref{ex:inseparable} the infimum
over the other centers is zero at \(p\). The next example keeps every
pairwise constant equal to one and locates the obstruction in \(Y\).

\begin{example}[Uniform separation in the \(K\)-topology]\label{ex:K}
Put \(X=\R\), \(a_n=1/n\), and \(F=\{a_n:n\in\N\}\). Let \(\tau\) be
the topological sum of \(Y\) with its Euclidean subspace topology and
\(F\) with the discrete topology. Define
\[
  r_n=\frac1{4n(n+1)},\qquad
  s_n(x)=\min\{1,|x-a_n|/r_n\}.
\]
These functions are \(\tau\)-continuous. The intervals \(\G{n}{1}\)
are pairwise disjoint, since \(a_n-a_{n+1}=1/(n(n+1))\) and
\(r_n+r_{n+1}<a_n-a_{n+1}\). Hence \(c_{ij}(s)=1\) for all \(i\ne j\).

At \(a_n\), sufficiently short Euclidean intervals centered at \(a_n\)
are open sublevels and form a local base. The subspace \(Y\) is open
in \(\nu_s\) and carries its original topology. These are exactly the
local bases of the classical \(K\)-topology on the line with \(K=F\)
\cite[\S31, Example~1]{Munkres}. The topology contains the Euclidean
topology, so it is Hausdorff, and \(F\) is closed discrete. Yet every
open neighborhood \(V\) of \(0\) contains \((-\delta,\delta)\setminus F\)
for some \(\delta>0\). Every \(a_n<\delta\) belongs to the closure of
\(V\), since every sufficiently small Euclidean interval about \(a_n\)
meets that punctured set. Hence \(0\) and the closed set \(F\) have no
disjoint open neighborhoods. The space fails regularity and is therefore
nonmetrizable.
\end{example}

\subsection{Metrization for closed discrete centers}\label{sec:discrete}

An indexed family \((U_i)_{i\in I}\) of subsets of \(X\) is \emph{discrete}
if each point has an open neighborhood meeting \(U_i\) for at most one
index \(i\). Example~\ref{ex:K}
exhibits the difference between this condition and pairwise disjointness.
We first record the elementary metric estimate used in both
representations.

\begin{lemma}[Cone pseudometric]\label{lem:cone}
Let \(d\le1\) be a metric on \(X\) and let \(h:X\to[0,1]\). Then
\begin{equation}\label{eq:cone}
 C_{d,h}(x,y)=|h(x)-h(y)|+\min\{h(x),h(y)\}\,d(x,y)
\end{equation}
is a pseudometric. Its only identifications of distinct points occur
within \(h^{-1}(0)\).
\end{lemma}

\begin{proof}
Write \(a=h(x),\,b=h(y),\,c=h(z)\), and \(m=\min\{a,c\}\). If \(b\ge m\),
both distance coefficients along \(x,y,z\) are at least \(m\), so the two
ordinary triangle inequalities suffice. If \(b<m\), the excess of the two
vertical increments over \(|a-c|\) is \(2(m-b)\). Moreover,
\[
 m d(x,z)\le b\bigl(d(x,y)+d(y,z)\bigr)+(m-b)
\]
because \(d\le1\). Adding the vertical increments gives the desired
inequality. Formula~\eqref{eq:cone} also gives the asserted zero pairs.
\end{proof}

In the one-point case \eqref{eq:cone} is the cone metric of
\cite[Theorem~1.2]{One}. For several points at height zero we add a
metric on their images in a second space.

The closed-discreteness hypothesis on the countably infinite set \(F\)
in the next theorem already forces \((X,\tau)\) to be noncompact.
The theorem characterizes metrizability without asserting strictness;
existence of a strict member of \(\Df\) is governed by noncompactness
of \(\cl{Y}{\tau}\), as stated in Theorem~\ref{th:compactness}\textup{(b)}.

\begin{theorem}[Discrete sublevels]\label{th:discrete}
Suppose that \(F\) is closed discrete in \((X,\tau)\), and let \(s_i\)
be gauges at its points. The following conditions are equivalent.
\begin{enumerate}
\item[\textup{(i)}] \(\nu_s\) is metrizable and \(F\) is closed discrete in
      \((X,\nu_s)\).
\item[\textup{(ii)}] There are \(\varepsilon_i>0\) such that the family
      \(\bigl(\G{i}{\varepsilon_i}\bigr)_{i\in\N}\) is discrete in \((X,\tau)\).
\end{enumerate}
For any levels as in \textup{(ii)} and any compatible metric \(d\le1\)
of \(\tau\), there is a compatible metric \(p\) of \(\nu_s\) satisfying
\begin{equation}\label{eq:at-center}
       p(a_i,x)=\min\{1,s_i(x)/\varepsilon_i\}\qquad (x\in X).
\end{equation}
The metric in the proof is complete whenever \(d\) is complete.
\end{theorem}

\begin{proof}
Assume (i) and take a compatible metric \(q\) of \(\nu_s\). Set
\(r_i=\tfrac14\dist_q(a_i,F\setminus\{a_i\})>0\). The
\(q\)-balls \(B_q(a_i,r_i)\) form a discrete family. Indeed, if
\(B_q(x,\delta)\) meets the balls of two distinct indices \(i,j\), then
\[
 q(a_i,a_j)<r_i+r_j+2\delta\le \tfrac12q(a_i,a_j)+2\delta .
\]
Hence \(q(a_i,a_j)<4\delta\), and therefore
\(r_i,r_j\le q(a_i,a_j)/4<\delta\). If the two balls meet
\(B_q(x,\delta)\), then
\(q(x,a_i)<\delta+r_i<2\delta\) and
\(q(x,a_j)<\delta+r_j<2\delta\). If this occurred for arbitrarily
small \(\delta\), every
neighborhood of \(x\) would meet \(F\) in at least two points. Closed
discreteness excludes this at every \(x\in X\). By \eqref{eq:raw}
each ball contains some \(\G{i}{\varepsilon_i}\). Every \(q\)-open set
is \(\tau\)-open, so the chosen sublevels are discrete in \(\tau\).

Conversely, assume (ii). Define \(u:X\to\ell^1(\N)\) and \(h:X\to[0,1]\) by
\[
  u_i(x)=\max\{0,1-s_i(x)/\varepsilon_i\},\qquad
  u(x)=(u_i(x))_{i\ge1},\qquad h(x)=1-\norm{u(x)}_1 .
\]
For every point \(x\), discreteness of the family
\(\bigl(\G{i}{\varepsilon_i}\bigr)_{i\in\N}\) gives a \(\tau\)-open
neighborhood meeting at most one such sublevel. On that neighborhood at
most one coordinate of \(u\) is nonzero, and that coordinate is continuous.
Thus \(u\) is norm-continuous. We have \(u(a_i)=\mathbf e_i\), where
\(\mathbf e_i\) is the \(i\)-th unit vector of \(\ell^1(\N)\),
and \(h^{-1}(0)=F\). Set
\begin{equation}\label{eq:discrete-metric}
       p(x,y)=\tfrac12\bigl(\norm{u(x)-u(y)}_1+C_{d,h}(x,y)\bigr).
\end{equation}
Lemma~\ref{lem:cone} gives the triangle inequality. The \(\ell^1\)
term separates the centers, so \(p\) is a metric. If
\(x\in\G{i}{\varepsilon_i}\), then \(u(x)=u_i(x)\mathbf e_i\) and
\(p(a_i,x)=1-u_i(x)\). Outside this sublevel,
\(\norm{\mathbf e_i-u(x)}_1=1+\norm{u(x)}_1\), giving \(p(a_i,x)=1\).
This proves \eqref{eq:at-center}.

Continuity of \(u\) and \(h\) gives \(\tau_p\subseteq\tau\).
If \(y\in Y\) and \(p(x_n,y)\to0\), then \(h(x_n)\to h(y)>0\). The
coefficient of \(d(x_n,y)\) in \eqref{eq:discrete-metric} is eventually
bounded below by \(h(y)/4\). Thus the two ambient topologies agree
at each \(y\in Y\). At \(a_i\), \eqref{eq:at-center} gives the
prescribed sublevels as a neighborhood base. These observations and
\eqref{eq:raw} give \(\tau_p=\nu_s\). The set \(Y=\{h>0\}\) is
\(p\)-open since \(|h(x)-h(y)|\le 2p(x,y)\), and different centers
are at \(p\)-distance one.

Suppose \(d\) is complete and \((x_n)\) is \(p\)-Cauchy. Both
\((u(x_n))\) and \((h(x_n))\) are Cauchy. Put \(L=\lim_n h(x_n)\).
For \(L>0\), the \(d\)-term makes \((x_n)\) \(d\)-Cauchy. Its \(d\)-limit
is also its \(p\)-limit. For \(L=0\), the norms \(\norm{u(x_n)}_1\)
tend to one. Two vectors on different coordinate axes, each of norm at
least \(1/2\), are at least one unit apart in \(\ell^1\). The vectors
therefore lie eventually on a single axis \(i\), and then
\(p(a_i,x_n)=h(x_n)\to0\).
\end{proof}

\begin{corollary}\label{cor:cd-representation}
Every member of \(\Df\) is induced by \eqref{eq:discrete-metric}.
If \(s,t\) satisfy Theorem~\ref{th:discrete}\textup{(ii)}, then
\begin{equation}\label{eq:cofinal}
 \nu_s\subseteq\nu_t
 \quad\Longleftrightarrow\quad
 \forall i\ \forall\varepsilon>0\ \exists\delta>0\quad
       \{t_i<\delta\}\subseteq\{s_i<\varepsilon\}.
\end{equation}
\end{corollary}

\begin{proof}
Given \(\sigma\in\Df\), take a compatible metric \(q\le1\) of \(\sigma\)
and put \(s_i(x)=q(x,a_i)\). These functions are \(\tau\)-continuous.
Their sublevels are \(q\)-balls, and \(Y\) is open in both spaces with
the same subspace topology. It follows point by point from
\eqref{eq:raw} that \(\sigma=\nu_s\). The theorem now applies.
For the order assertion, \eqref{eq:at-center} identifies the local
bases at each center. The ambient bases agree on \(Y\), so inclusion
is exactly the displayed cofinality condition.
\end{proof}

The proof of Theorem~\ref{th:discrete} also works for a closed discrete
set indexed by an arbitrary set \(I\), using \(\ell^1(I)\). Countability
has a different role in the next representation.

\section{Distance coordinates on the closure of the centers}\label{sec:profiles}

In \eqref{eq:discrete-metric} distinct centers are a unit apart.
Example~\ref{ex:ambient} requires a representation in which a sequence
of distinct centers can converge. Fix a compatible metric \(d\le1\)
of \(\tau\). On the Hilbert cube
\(Q=[0,1]^{\N}\) use the product metric
\[
     k(v,w)=\sum_{i=1}^{\infty}2^{-i}|v_i-w_i|.
\]
For a coarsening \(\sigma\), the set \(\cl{F}{\sigma}\) is separable
even if \(X\) is not. Distances to the enumerated points of \(F\) suffice
to detect convergence to any point in that closure. Outside it, equality
of the subspace topologies already gives the ambient local topology.

\begin{theorem}[Representation for arbitrary countable \(F\)]\label{th:cube}
Let \(v:X\to Q\) and \(h:X\to[0,1]\) be \(\tau\)-continuous. Suppose that
\(Z=h^{-1}(0)\) contains \(F\) and that \(\rest{v}{Z}\) is injective. Put
\begin{equation}\label{eq:cube-metric}
    \rho(x,y)=k(v(x),v(y))+C_{d,h}(x,y).
\end{equation}
Then \(\rho\) is a metric with \(\tau_\rho\subseteq\tau\). Its topology
belongs to \(\Lf\) if and only if for every \(y\in Y\cap Z\) and every
sequence \((y_n)\) in \(Y\),
\begin{equation}\label{eq:trace-condition}
  h(y_n)\longrightarrow 0,\quad v(y_n)\longrightarrow v(y)
       \quad\Longrightarrow\quad d(y_n,y)\longrightarrow 0 .
\end{equation}
Every \(\sigma\in\Lf\) arises in this way. More precisely, for any
compatible metric \(q\le1\) of \(\sigma\), one may take
\begin{equation}\label{eq:canonical-profile}
     v_i(x)=q(x,a_i),\qquad h(x)=\dist_q(x,F),\qquad
     Z=\cl{F}{\sigma}.
\end{equation}
\end{theorem}

\begin{proof}
By Lemma~\ref{lem:cone}, \(\rho\) is a pseudometric whose only possible
identifications are at height zero, where \(v\) separates points.
Continuity of \(v,h\) gives \(\tau_\rho\subseteq\tau\).
At a point of positive height, \(\rho(x_n,x)\to0\) forces
\(h(x_n)\to h(x)>0\) and hence \(d(x_n,x)\to0\). At \(y\in Z\),
\[
      \rho(x,y)=k(v(x),v(y))+h(x).
\]
For \(y\in Y\cap Z\), condition~\eqref{eq:trace-condition} is therefore
precisely continuity of the inverse identity on \(Y\) at \(y\), by the
sequential criterion for metric spaces. This proves the equivalence.

Now choose \(q\) for a given \(\sigma\) and use \eqref{eq:canonical-profile}.
Each coordinate and the distance to \(F\) are \(q\)-continuous. The
coordinates give a continuous map into the product \(Q\), so \(v,h\) are
also \(\tau\)-continuous. If \(z\in Z\) and \(v(x_n)\to v(z)\), for every
\(\eta>0\) there is \(a_i\) with \(q(z,a_i)<\eta\). For this fixed \(i\),
\[
 \limsup_{n\to\infty}q(x_n,z)
      \le \limsup_{n\to\infty}\bigl(v_i(x_n)+v_i(z)\bigr)
      =2q(z,a_i)<2\eta .
\]
Thus \(q(x_n,z)\to0\). Taking a constant sequence shows that
\(\rest{v}{Z}\) is injective. Applied within \(Y\), the same argument
gives \eqref{eq:trace-condition} because \(d\) and \(q\) induce the
same topology there. At any \(z\in Z\), \(\rho\)-convergence now implies
\(q\)-convergence, and \(q\)-convergence implies \(\rho\)-convergence
by the formula at height zero. If \(x\notin Z\), the set \(X\setminus Z\)
is a common open neighborhood of \(x\) contained in \(Y\). Hence \(q\)
and \(d\) give the same ambient convergence at \(x\), as do \(\rho\) and
\(d\) by positivity of \(h(x)\). This proves \(\tau_\rho=\sigma\).
\end{proof}

The two representations treat Cauchy sequences near \(F\) differently.
In \eqref{eq:discrete-metric} a Cauchy sequence whose heights tend to zero
eventually selects one center. In the compact cube, a sequence can
instead approach an additional limit of coordinate vectors.

\begin{proposition}\label{prop:metric-complete}
Under the hypotheses of Theorem~\ref{th:cube}, assume \(d\) is complete
and define
\[
     E_0=\bigcap_{j\ge1}\overline{v(\{h<1/j\})}^{\,Q}.
\]
The metric \(\rho\) in \eqref{eq:cube-metric} is complete if and only if
\(E_0=v(Z)\).
\end{proposition}

\begin{proof}
Always \(v(Z)\subseteq E_0\). If \(w\in E_0\), choose \(x_j\) with
\(h(x_j)<1/j\) and \(k(v(x_j),w)<1/j\). Since \(d\le1\), formula
\eqref{eq:cube-metric} makes \((x_j)\) \(\rho\)-Cauchy. Any limit \(z\)
has \(h(z)=0\) and \(v(z)=w\). This proves necessity.

Conversely, let \((x_j)\) be \(\rho\)-Cauchy. The heights tend to
some \(L\ge0\), and \((v(x_j))\) has a limit \(w\) in the complete cube.
If \(L>0\), then \((x_j)\) is \(d\)-Cauchy, and its \(d\)-limit is a
\(\rho\)-limit by continuity. If \(L=0\), for each \(n\) all sufficiently
late terms lie in \(\{h<1/n\}\), whence \(w\in E_0\). Writing
\(w=v(z)\) with \(z\in Z\) gives \(\rho(x_j,z)\to0\).
\end{proof}

For instance, let \(X=F\sqcup\{b\}\) be discrete and use the zero-one
metric for both \(q\) and \(d\) in \eqref{eq:canonical-profile}. Then
\(Z=F\), \(h(b)=1\), and \(v(a_n)\) tends in \(Q\) to the constant vector
\(\mathbf 1\). This vector is missing from \(v(F)\). Thus the specified
cube metric is incomplete even on this completely metrizable space.

\subsection{Complete metrizability and Borel sets}\label{sec:preservation}

The criterion in Proposition~\ref{prop:metric-complete} concerns a
particular metric. At the level of topologies, complete metrizability
is controlled by the subspace carried by the closure of \(F\).

\begin{theorem}\label{th:polish}
Let \(\tau\) and \(\sigma\) be metrizable topologies on \(X\) inducing
the same topology on \(Y=X\setminus F\), where \(F\) is countable.
No inclusion between the two topologies is required.
\begin{enumerate}
\item[\textup{(i)}] \(\Bor(X,\tau)=\Bor(X,\sigma)\), and separability
is equivalent for the two topologies.
\item[\textup{(ii)}] If \((X,\tau)\) is completely metrizable, then
\((X,\sigma)\) is completely metrizable if and only if
\(\cl{F}{\sigma}\), with its \(\sigma\)-subspace topology, is completely
metrizable.
\item[\textup{(iii)}] If \((X,\tau)\) is Polish, the condition in
\textup{(ii)} is necessary and sufficient for \((X,\sigma)\) to be Polish.
\end{enumerate}
\end{theorem}

\begin{proof}
For \(U\in\tau\) choose \(V\in\sigma\) with \(U\cap Y=V\cap Y\).
Then \(U\mathbin{\triangle}V\subseteq F\) is countable, hence Borel
in both metrizable spaces. Thus every \(\tau\)-open set is
\(\sigma\)-Borel. Symmetry gives equality of the Borel
\(\sigma\)-algebras. If either space is separable, its subspace \(Y\)
is separable for the common metric topology. A countable dense subset of
\(Y\), together with \(F\), is dense in both topologies. This proves (i).

Assume \((X,\tau)\) is completely metrizable. Since \(F\) is countable,
\(Y\) is a \(G_\delta\) in \((X,\tau)\) and is completely metrizable
in its common topology. Fix a metric completion \(T\) of \((X,\sigma)\)
for some compatible metric. By the absolute \(G_\delta\) characterization
\cite[Theorem~4.3.23]{Engelking}, \(Y\) is a \(G_\delta\) in \(T\).
If \(K=\cl{F}{\sigma}\) is completely metrizable, it too is a
\(G_\delta\) in \(T\). Hence \(X=Y\cup K\) is a \(G_\delta\) in \(T\),
as a finite union of \(G_\delta\) sets, and is completely metrizable.
The reverse implication holds because \(K\) is closed in \((X,\sigma)\).
Part (iii) follows from (i) and (ii).
\end{proof}

This argument extends the \(G_\delta\) argument for compact remainders
in \cite[Theorem~2.2]{HJW} and for finite exceptional sets in
\cite[Proposition~7.1]{Finite}. In particular, if both topologies
keep \(F\) closed discrete, complete metrizability is equivalent
in the two spaces. Without a condition on \(\cl{F}{\sigma}\) it
can be lost. Take \(X=[0,1]\sqcup\mathbb Q\), with both summands open
and with the usual topology on the interval. Give \(F=\mathbb Q\) the
discrete topology for \(\tau\) and its usual topology for \(\sigma\).
Then \(\sigma\subseteq\tau\) and \((X,\tau)\) is Polish. The closed
summand \((\mathbb Q,\rest{\sigma}{F})\) is a nonempty countable union
of nowhere dense singletons. By the Baire category theorem it admits
no compatible complete metric, and hence neither does \((X,\sigma)\).

\section{Joins and lower bounds}\label{sec:order}

The \emph{meet} of two members of an ordered family is their greatest
lower bound within that family. Their intersection as collections of
open sets is always a topology, but it can fall outside the family.

\begin{proposition}\label{prop:join}
The family \(\Lf\) is closed under nonempty countable joins in the
lattice of all topologies on \(X\). The same is true of \(\Df\) when
\(F\) is \(\tau\)-closed discrete.
\end{proposition}
\begin{proof}
For a sequence of compatible metrics \(q_j\le1\), the metric
\(\sum_{j\ge1}2^{-j}q_j\) is the pullback of the product metric under
the diagonal map into \(\prod_j(X,q_j)\). Its topology is generated
by all the individual topologies and hence is their join. Finite
families can be repeated to give a sequence. The join is contained in
\(\tau\) and contains any one member, so its restriction to \(Y\) is
the common topology. Closed discreteness persists under refinement.
\end{proof}

For the next result let \(F\) be \(\tau\)-closed discrete. Given two
systems \(s,t\), write \(m_i=\min\{s_i,t_i\}\). Directly from
\eqref{eq:raw},
\begin{equation}\label{eq:min}
                     \nu_m=\nu_s\cap\nu_t .
\end{equation}
Indeed, \(\{m_i<r\}=\{s_i<r\}\cup\{t_i<r\}\). If the two gauges admit
different levels inside an open set containing \(a_i\), their smaller
level works for the union. This identity alone makes no separation
assumption.

\begin{theorem}[Meets with closed discrete centers]\label{th:cd-meet}
Let \(s,t\) satisfy Theorem~\ref{th:discrete}\textup{(ii)}. The topologies
\(\nu_s,\nu_t\) have a common lower bound in \(\Df\) if and only if
there are \(\varepsilon_i>0\) for which
\(\bigl(\{m_i<\varepsilon_i\}\bigr)_{i\in\N}\) is a discrete family in
\((X,\tau)\). Whenever such a lower bound exists, the intersection
\(\nu_s\cap\nu_t\) is their meet in \(\Df\).
\end{theorem}

\begin{proof}
Given a common lower bound \(\lambda\in\Df\), take a discrete family
\((W_i)\) of \(\lambda\)-open neighborhoods of the centers, using the
ball construction in the proof of Theorem~\ref{th:discrete}. Each \(W_i\)
is open in both \(\nu_s\) and \(\nu_t\), so it contains
\(\{m_i<\varepsilon_i\}\) for a sufficiently small \(\varepsilon_i\).
The family \((W_i)\) is discrete also in \(\tau\), which proves necessity.
Conversely, the discrete sublevels of \(m\) give \(\nu_m\in\Df\) by
Theorem~\ref{th:discrete}. Identity~\eqref{eq:min} identifies this
lower bound with the intersection, hence with the meet.
\end{proof}

Write \(\alpha_{\mathrm{cr}}\) for the weakest topology on \(X\) making
all continuous maps \((X,\alpha)\to[0,1]\) continuous. If \(\alpha\)
contains a Hausdorff metrizable topology, these functions separate points.
The following criterion also covers intersections that fail complete
regularity.
\begin{proposition}\label{lem:reflection}
Suppose \(\sigma_1,\sigma_2\in\Lf\) have a common lower bound
\(\lambda_0\in\Lf\). Put \(\alpha=\sigma_1\cap\sigma_2\). Their meet
in \(\Lf\) exists exactly when \(\alpha_{\mathrm{cr}}\) is metrizable,
and then equals \(\alpha_{\mathrm{cr}}\).
\end{proposition}
\begin{proof}
Every metrizable lower bound \(\lambda\) is generated by its bounded
real-valued continuous functions. Each is \(\alpha\)-continuous since
\(\lambda\subseteq\alpha\). Thus \(\lambda\subseteq\alpha_{\mathrm{cr}}\).
In particular \(\lambda_0\subseteq\alpha_{\mathrm{cr}}\subseteq\tau\),
so the topology on \(Y\) is preserved. If \(\alpha_{\mathrm{cr}}\) is
metrizable it is therefore the meet.

Conversely let \(\mu\) be a meet and \(d_0\) a compatible metric of
\(\lambda_0\). For every \(\alpha\)-continuous \(f:X\to[0,1]\), the
metric \(d_0(x,y)+|f(x)-f(y)|\) induces a topology between
\(\lambda_0\) and \(\alpha\), hence a common lower bound in \(\Lf\).
Consequently \(f\) is \(\mu\)-continuous. This gives
\(\alpha_{\mathrm{cr}}\subseteq\mu\), proving equality.
\end{proof}

\begin{theorem}\label{th:arens}
There are two coarsenings in \(\Lf\) on a countable discrete space
whose intersection is zero-dimensional and Hausdorff and which have a
common lower bound in \(\Lf\), but have no meet in \(\Lf\).
\end{theorem}

\begin{proof}
Take distinct points \(p,p_n,x_{n,m}\), \(n,m\in\N\), give their union
\(X\) the discrete topology \(\tau\), and put
\(F=\{p\}\cup\{p_n:n\in\N\}\). Let \(\sigma_1\) be the topological sum of
the convergent sequence \(p_n\to p\) and the isolated points \(x_{n,m}\).
Let \(\sigma_2\) be the sum of the isolated point \(p\) and the convergent
rows \(x_{n,m}\to p_n\) for \(n\) fixed and \(m\to\infty\).
Both spaces are metrizable and both induce the discrete topology on \(Y\).

In \(\alpha=\sigma_1\cap\sigma_2\), the \(x_{n,m}\) are isolated and
a neighborhood base at \(p_n\) consists of the tails of its row together
with \(p_n\). A base at \(p\) consists of the sets
\begin{equation}\label{eq:arens-base}
 V(N,k)=\{p\}\cup\bigcup_{n\ge N}
 \bigl(\{p_n\}\cup\{x_{n,m}:m\ge k(n)\}\bigr),
 \qquad N\in\N,\quad k:\N\to\N .
\end{equation}
Indeed \(\sigma_1\) requires the tail of centers, and \(\sigma_2\)
requires a tail of each included row. This is the classical Arens
space \(S_2\) \cite{Arens,LiuLin}. For any sequence \((V_j)\) of open
neighborhoods of \(p\), choose distinct \(n_j\) and points
\(x_{n_j,m_j}\in V_j\) using \eqref{eq:arens-base}. Deleting the
selected points from \(X\) leaves an open neighborhood of \(p\),
since it removes at most one point from each row. It contains none
of the \(V_j\) as a subset. Thus \(\alpha\) is not first countable.

To obtain a metrizable lower bound, use the Euclidean metric of the
planar configuration
\[
      p=(0,0),\qquad p_n=(1/n,0),\qquad
      x_{n,m}=(1/n,1/(nm)).
\]
The two prescribed convergences hold in this metric and the row entries
are isolated. The induced topology \(\lambda_0\) therefore lies below
both \(\sigma_1,\sigma_2\) and belongs to \(\Lf\). In particular \(\alpha\)
is Hausdorff. The sets in \eqref{eq:arens-base} are clopen. A row tail
together with its center is also clopen, as its complement contains
all the other rows. These sets and the isolated singletons give a clopen
base, hence \(\alpha\) is completely regular. Proposition~\ref{lem:reflection}
now rules out a meet.
\end{proof}

\subsection{Strict coarsenings and relative compactness}\label{sec:strict}

Finiteness of \(F\) in the earlier strictness criterion
\cite[Theorem~6.1]{Finite} guarantees that a witness sequence can be
chosen outside \(F\). For a countable exceptional set, a sequence of
centers can itself witness strictness, as in Example~\ref{ex:ambient}.

\begin{lemma}\label{lem:witness}
For \(\sigma\in\Lf\), strictness is equivalent to the existence of
a sequence of distinct points \(z_n\), with \(\tau\)-closed discrete
range, converging in \(\sigma\) to a point \(z\) outside the range.
The sequence may be chosen either entirely in \(F\), or entirely in
\(Y\) with \(z\in F\). If \(\sigma\in\Df\), the latter choice is always
possible.
\end{lemma}
\begin{proof}
If \(\sigma\subsetneq\tau\), choose \(U\in\tau\) and \(z\in U\)
that is not a \(\sigma\)-interior point of \(U\). Metrizability of
\(\sigma\) gives distinct \(z_n\in X\setminus U\) converging to \(z\)
in \(\sigma\). Indeed each shrinking neighborhood meets \(X\setminus U\),
and finitely many previously chosen points can be excluded.
Any \(\tau\)-accumulation point of the range lies in the closed set
\(X\setminus U\) and is the \(\tau\)-limit of a subsequence. That
subsequence would have two different \(\sigma\)-limits. The range is
therefore \(\tau\)-closed discrete. Pass to an infinite subsequence
in \(F\) or in \(Y\). In the latter case \(z\in Y\) would also give
\(\tau\)-convergence by equality of the subspace topologies, so \(z\in F\).
If \(\sigma\in\Df\), an infinite sequence of distinct centers cannot
converge in \(\sigma\), and only the latter alternative remains.
Conversely, the complement of any such range is a \(\tau\)-open
neighborhood of \(z\) that contains none of the terms.
\end{proof}

The witness in Lemma~\ref{lem:witness} forces \((X,\tau)\) to be
noncompact. For a strict member of \(\Df\), its range lies in \(Y\),
so \(\cl{Y}{\tau}\) must be noncompact as well.
For the converse constructions, we use the following elementary fact
about a subset \(S\) of a metric space. Its closure is noncompact exactly
when \(S\) contains a countably
infinite subset closed discrete in the whole space. For the forward
direction choose \(w_n\in\overline S\) with no convergent subsequence
and approximate \(w_n\) by \(z_n\in S\) within \(1/n\). Then \((z_n)\)
has no convergent subsequence in the whole space, since \(\overline S\)
is closed. An infinite subsequence of distinct terms has closed discrete
range. The converse follows from sequential compactness of a compact
metric space.

\begin{theorem}[The compactness threshold]\label{th:compactness}
Assume \(F\) is countably infinite.
\begin{enumerate}
\item[\textup{(a)}] \(\Lf=\{\tau\}\) if and only if \((X,\tau)\) is compact.
If \((X,\tau)\) is noncompact, then for any distinct \(a,b\in F\) there
are two strict members of \(\Lf\) and a single sequence with distinct limits
\(a\) and \(b\) in the respective topologies.
\item[\textup{(b)}] Suppose \(F\) is \(\tau\)-closed discrete. Then
\(\Df=\{\tau\}\) if and only if \(\cl{Y}{\tau}\) is compact. When
\(\cl{Y}{\tau}\) is noncompact, the two coarsenings in \textup{(a)}
can be chosen in \(\Df\), with the witness sequence in \(Y\).
\end{enumerate}
In each noncompact alternative the indicated pair admits no common
Hausdorff lower topology on \(X\).
\end{theorem}

\begin{proof}
In (a), when \(X\) is compact, the identity from \((X,\tau)\) to
\((X,\sigma)\) is a continuous bijection from a compact space to a
Hausdorff space, hence a homeomorphism. If \(X\) is noncompact,
choose an infinite closed discrete sequence \(D=\{z_n:n\in\N\}\)
and delete \(a,b\) if necessary. For each \(c\in\{a,b\}\), apply
Theorem~\ref{th:finite-tails} with the single exceptional point \(c\),
the row \((z_n)\), and bounds \(2^{-n}\). The separation condition is
vacuous for one center. The resulting metrizable coarsening agrees
locally with \(\tau\) off \(c\) and satisfies \(z_n\to c\).
Thus the one-point construction makes a closed discrete sequence
converge to a prescribed point while retaining the original topology
off that point. Both resulting topologies induce \(\rest{\tau}{Y}\),
and both are strict by Lemma~\ref{lem:witness}.

For (b), if \(\cl{Y}{\tau}\) is compact, Lemma~\ref{lem:witness}
precludes a strict member of \(\Df\). Otherwise use the preceding
fact with \(S=Y\) to choose a \(\tau\)-closed discrete
\(D=\{z_n:n\in\N\}\subseteq Y\). To keep \(F\) discrete in both
coarsenings, first give \(D\) positive distance from all of \(F\).
For any compatible metric \(d_0\le1\) of \(\tau\), set
\[
 f(x)=\frac{\dist_{d_0}(x,F)}
            {\dist_{d_0}(x,F)+\dist_{d_0}(x,D)},\qquad
 d(x,y)=d_0(x,y)+|f(x)-f(y)|.
\]
The denominator is positive because \(D,F\) are disjoint and closed.
The continuous function \(f\) is zero on \(F\) and one on \(D\).
Thus \(d\) induces \(\tau\) and \(\dist_d(F,D)\ge1\), where the latter
denotes the infimum of the distances between the two sets.

For \(c\in\{a,b\}\), apply the one-center case of
Theorem~\ref{th:finite-tails}; formula~\eqref{eq:extremal} gives
\begin{align*}
 g_c(x)&=\min\bigl\{d(x,c),\inf_{n\ge1}(2^{-n}+d(x,z_n))\bigr\},\\
 p_c(x,y)&=\min\{d(x,y),g_c(x)+g_c(y)\}.
\end{align*}
Its topology agrees locally with \(\tau\) away from \(c\), and
\(p_c(c,z_n)=g_c(z_n)\le2^{-n}\). For any \(t\in F\setminus\{c\}\),
\[
 p_c(c,t)=g_c(t)\ge
       \min\{\dist_d(c,F\setminus\{c\}),1\}>0 .
\]
The right side is independent of \(t\), so \(c\) is isolated in the
induced topology on \(F\). Local agreement away from \(c\) shows that
every other center remains isolated in \(F\), and that \(Y\) is open.
Thus \(\tau_{p_a},\tau_{p_b}\) are strict members of \(\Df\),
again by Lemma~\ref{lem:witness}. In either part of the theorem a
topology below both coarsenings inherits both limits of \((z_n)\), so
it cannot be Hausdorff.
\end{proof}

For example, take the topological sum \(X=[0,1]\sqcup\N\) with \(F=\N\).
The full family contains a pair without a Hausdorff lower bound,
whereas \(\Df=\{\tau\}\). More generally, Theorem~\ref{th:compactness}
shows that \(\Lf\) is downward directed, or is a lattice, exactly when
\(X\) is compact. For \(\Df\) the corresponding condition is compactness
of \(\cl{Y}{\tau}\). In both cases the family is then a singleton.

\section*{AI Use Declaration}
The authors declare that GPT-5.6 Sol was used solely for language polishing and editorial assistance. All mathematical ideas, proofs, and results presented in this manuscript are entirely the work of the authors.

\end{document}